\documentclass[11pt,a4paper]{amsart}
\usepackage[T1]{fontenc}
\usepackage[utf8]{inputenc}
\usepackage{lmodern}
\usepackage{amsmath,amssymb}
\usepackage[inner=21mm,outer=30mm,top=20mm,bottom=22mm]{geometry}
\usepackage{microtype}
\usepackage[hidelinks]{hyperref}
\hypersetup{
  pdftitle={Flags, faces and Kalai's 3 to the d conjecture},
  pdfsubject={Complete flags and the number of faces of a convex polytope},
  pdfauthor={Andriy Bondarenko and Daria Poliakova},
  pdfkeywords={convex polytope, flags, faces, central symmetry}
}

\newtheorem{theorem}{Theorem}
\newtheorem{corollary}{Corollary}
\newtheorem{proposition}{Proposition}

\theoremstyle{definition}
\newtheorem*{definition}{Definition}
\newtheorem*{remark}{Remark}
\newcommand{\F}{\mathcal F}
\newcommand{\gm}[1]{\left\langle #1\right\rangle}
\DeclareMathOperator{\rk}{rk}
\DeclareMathOperator{\aff}{aff}
\DeclareMathOperator{\vol}{vol}
\DeclareMathOperator{\av}{av}

\title{Flags, faces and Kalai's $3^d$ conjecture}
\author{Andriy Bondarenko}
\address{Department of Mathematical Sciences, Norwegian University of Science and Technology (NTNU), 7491 Trondheim, Norway}
\email{andriybond@gmail.com}
\author{Daria Poliakova}
\address{Department of Mathematics, Universit\"at Hamburg, Bundesstra\ss e 55, 20146 Hamburg, Germany}
\email{polydarya@gmail.com}

\begin{document}
\begin{abstract}
Let $\F(P)$ and $N(P)$ be the numbers of complete flags and nonempty faces of a convex $d$-polytope $P$.
B\'ar\'any asked whether $\F(P)\le c_d N(P)$.
We prove that $\F(P)\le d!\,N(P)^4/(6\sqrt{3})^d$.
To our knowledge this is the first polynomial bound in $N(P)$ whose degree is independent of $d$.
The dependence of the coefficient on $d$ allows us to deduce from results of Kuperberg and Winter that every centrally symmetric $d$-polytope has at least $(3\sqrt{3}\,\pi)^{d/4}$ nonempty faces.
This proves a weak form of Kalai's $3^d$ conjecture.
\end{abstract}

\maketitle

\section{Introduction}

How much does the number of faces of a polytope tell us about the number of its complete flags?
Write $N(P)$ for the number of nonempty faces of a $d$-polytope $P$, including $P$ itself, and $\F(P)$ for the number of chains $F_0\subsetneq\cdots\subsetneq F_d=P$ with $\dim F_i=i$.
For polygons $\F(P)=N(P)-1$. In dimension~$3$ each edge belongs to $4$ flags, so Euler's formula gives $\F(P)=2N(P)-6$.

B\'ar\'any asked whether for each $d$ there is a constant $c_d$ such that
\begin{equation}\label{eq:barany}
  \F(P)\le c_d N(P)
\end{equation}
for every $d$-polytope $P$ \cite{ref9,ref10}.
For simplicial polytopes $c_d=d!$ suffices since each facet belongs to $d!$ flags.
The same holds for simple polytopes by duality.

The linear bound still holds in dimension~$4$. Write $f_i$ for the number of $i$-faces.
Each vertex figure has at most $3$ times as many edges as vertices by planarity.
Summing over the vertex figures gives $\F(P)\le 4\cdot3\cdot2f_1<12N(P)$ by Euler's formula (cf.~\cite[Section~4]{ref18}).

In dimension~$5$ we obtain $\F(P)=O(N(P)^{4/3})$.
Each $3$-face $D$ lies in $2$ facets and has at most $12f_2(D)$ flags by duality and planarity.
Thus $\F(P)$ is at most $24$ times the number of incidences between $2$-faces and $3$-faces.
Since $F=P\cap\aff F$ for each nonempty face $F$, we can apply the Szemer\'edi--Trotter bound for flats of consecutive dimensions \cite[Theorem~1 and Lemma~4]{ref12} to their affine hulls.

For general $d$ the flag upper bound theorem of Bayer and Billera \cite[Section~7]{ref2} gives
\[
  \F(P)\le\F(C(n,d))=O_d(n^{\lfloor d/2\rfloor}),\qquad n=f_0,
\]
where $C(n,d)$ is the cyclic polytope (see also \cite[Corollary~6.6]{ref3} and \cite[Theorem~3.9]{ref1}).
Since $n\le N(P)$, this gives exponent $\lfloor d/2\rfloor$.

Our main result gives an exponent independent of the dimension.

\begin{theorem}\label{thm:flags}
For every convex $d$-polytope $P$ we have
\begin{equation}\label{eq:main}
  \frac{\F(P)}{d!}\le \frac{N(P)^4}{(6\sqrt{3})^d}.
\end{equation}
\end{theorem}

To the best of our knowledge this is the first bound $\F(P)\le c_d N(P)^\alpha$ with an absolute exponent~$\alpha$.
B\'ar\'any's question asks for $\alpha=1$.
Cutting a flag in half gives $\alpha=3$ (see the remark at the end of Section~\ref{sec:technicalities}).
We have singled out \eqref{eq:main} because the dependence of its leading coefficient $d!/(6\sqrt{3})^d$ on $d$ is crucial for the application below.

In 1989 Kalai \cite{ref8} conjectured that every centrally symmetric $d$-polytope has at least $3^d$ nonempty faces.
The cube has exactly this many, since each coordinate can be fixed at either endpoint or left free.
Its polar, the cross-polytope, has the same number of faces.

\newpage
\setlength{\abovedisplayskip}{4pt plus 1pt minus 1pt}
\setlength{\belowdisplayskip}{4pt plus 1pt minus 1pt}
\setlength{\abovedisplayshortskip}{1pt}
\setlength{\belowdisplayshortskip}{3pt}
The conjecture holds for simplicial and simple polytopes by a theorem of Stanley \cite{ref16}.
Chambers and Portnoy \cite{ref4} proved it for unconditional polytopes.
Independently, Sanyal and Winter \cite{ref15} proved the bound for the larger class of proper locally anti-blocking polytopes and characterised the equality cases.
Sanyal, Werner and Ziegler \cite{ref14} proved the conjecture in dimension~$4$.
In October 2026 Kitamura \cite{kitamura} posted an AI-assisted proof in dimension~$5$, formalised in Lean.
De Loera, Fang, Guo, Lu, Morales, Yao and Zheng \cite{ref5} simplified their independently obtained proof and also characterised the equality cases.

Every $d$-polytope has at least $2^{d+1}-1$ nonempty faces, with equality for the simplex.
Does central symmetry alone improve the base of this exponential bound?
More precisely, is there an absolute $\varepsilon>0$ such that
\begin{equation}\label{eq:weak}
  N(P)\ge (2+\varepsilon)^d
\end{equation}
for every centrally symmetric $d$-polytope?
This question was raised at the Jerusalem combinatorics seminar in November 2020 and recorded by Kalai \cite{ref11}.

We connect the two questions by showing that a weakening of the bound in B\'ar\'any's question implies a weak form of Kalai's conjecture.
For centrally symmetric $P$, results of Kuperberg and Winter give a lower bound on $\F(P)$.
Comparing it with the quartic upper bound \eqref{eq:main} gives \eqref{eq:weak}.

\begin{corollary}\label{cor:kalai}
Every centrally symmetric convex $d$-polytope $P$, $d\ge1$, satisfies
\[
  N(P)\ge(3\sqrt{3}\,\pi)^{d/4}>2.01^d.
\]
\end{corollary}
\begin{proof}
Let $P^\circ$ denote the polar of $P$.
Kuperberg's lower bound for the volume product \cite[Corollary~1.6]{ref13} implies
\[
 \vol(P)\vol(P^\circ)\ge\frac{\pi^d}{d!}.
\]
Winter \cite[Corollary~2]{ref17} proved that
\[
 \vol(P)\vol(P^\circ)\le\frac{2^d\,\F(P)}{(d!)^2}.
\]
Combining these two inequalities with Theorem~\ref{thm:flags} gives
\[
 \left(\frac{\pi}{2}\right)^d\le\frac{\F(P)}{d!}
 \le\frac{N(P)^4}{(6\sqrt{3})^d}.
 \qedhere
\]
\end{proof}

Neither Winter's inequality nor our proof of Corollary~\ref{cor:kalai} relies on OpenAI's announced proof of the symmetric Mahler conjecture \cite{mahler}.
If we use the sharp lower bound $4^d/d!$ for the volume product from \cite[Theorem~1.1]{mahler}, Winter's inequality gives $\F(P)\ge 2^d d!$.
With this stronger input, a refinement of our argument in which we weight faces by dimension gives $N(P)\ge 2.4^d$.
We have not yet digested the AI-generated argument for this stronger bound.
Since we do not see how to reach the conjectured base $3$ along these lines, we present only the simpler proof, which already answers \eqref{eq:weak} affirmatively.

\subsection*{Outline of the proof}
Suppose that $d+1=4k$. We cut a flag into $4$ equal parts.
To count flags, we must count the possible triples of faces at the cuts and the ways to fill the $4$ remaining intervals.
We show that the $3$ cut faces can be recovered from just $2$ faces of $P$.
This accounts for $2$ of the $4$ factors $N(P)$.

To obtain the third factor we mark $2k$ of the last $3k$ steps of the flag and construct a face by moving up one rank at each marked step.
The main point is that the more ways there are to fill the first two quarters, the more choices we have in this construction, on average.
For a fixed flag, different markings give disjoint sets of faces, so we gain a factor of $\binom{3k}{2k}$.
Reversing the order gives the fourth factor $N(P)$ and the same gain once more.

\subsection*{Acknowledgments}
A.~Bondarenko was supported in part by Grant 334466 of the Research Council of Norway.
D.~Poliakova was supported by the Deutsche Forschungsgemeinschaft (DFG, German Research Foundation), SFB-Gesch\"aftszeichen 1624 -- Projektnummer 506632645.
The authors gratefully acknowledge the assistance of OpenAI's ChatGPT in the exploratory discussions that led to the proof, in developing and checking the arguments, and in preparing the manuscript.

\newpage
\section{Cutting and marking a flag}\label{sec:cutting}

Put $\rk X=\dim X+1$ and $r=d+1$, and write
$C=(\varnothing=C_0\subsetneq\cdots\subsetneq C_r=P)$ for a complete flag.
For $A\subseteq Y$ let $\F(A,Y)$ count complete flags in $[A,Y]$.
Write $\gm{\cdot}_C$ for the geometric mean over all complete flags of $P$.

To relate the total number of flags to the numbers of flags in smaller intervals, we introduce a measure of flag abundance in an interval.

\begin{definition}[Flag abundance]
We normalise by the flag count of a simplex of the same rank.
\[
  u(A,Y)=\frac{\F(A,Y)}{(\rk Y-\rk A)!},\qquad
  F_{a,b}=\gm{u(C_a,C_b)}_C\qquad(0\le a\le b\le r).
\]
\end{definition}

Thus $F_{a,a}=1$ and $F_{0,r}=\F(P)/r!$.

To record a flag cut at rank $i$, we specify the cut face $C_i$ and the flags below and above it.
With at most $N(P)$ choices for $C_i$, this suggests $F_{0,r}\le N(P)F_{0,i}F_{i,r}$.
The normalisation saves a further factor of $\binom ri$.
One might expect to pay one factor of $N(P)$ per cut.
Making the cuts simultaneously gives us \emph{bulk pricing}, with $3$ cuts costing only $2$ factors of $N(P)$.

\begin{proposition}[Cutting]\label{prop:cut}
If $r=4k$, then
\[
 \frac{\F(P)}{(4k)!}\le
 \frac{N(P)^2}{\binom{4k}{k,k,k,k}}F_{0,k}F_{k,2k}F_{2k,3k}F_{3k,4k}.
\]
\end{proposition}
\begin{proof}
Given $A\subsetneq B\subsetneq D$, choose $X\subseteq D$ maximal with $X\cap B=A$.
We claim that the smallest face $X\vee B$ containing $X$ and $B$ is $D$.
Otherwise some cover $X'$ of $X$ in $D$ is not contained in $X\vee B$.
Then $X'\cap(X\vee B)=X$, so $X'\cap B=A$, a contradiction.
Thus $(B,X)$ determines $(A,B,D)$.

For $(A,B,D)=(C_k,C_{2k},C_{3k})$ both $B$ and $X$ contain $C_k$, so there are at most $N(P)^2$ triples.
Let $T(C)$ count the flags with the same triple as $C$.
Since $\sum_C 1/T(C)$ counts each triple once, AM--GM gives
\[
 \frac{\F(P)}{\gm{T(C)}_C}\le\sum_C\frac{1}{T(C)}\le N(P)^2.
\]
Filling the $4$ intervals independently gives $\gm{T(C)}_C=(k!)^4\prod_{j=0}^3 F_{jk,(j+1)k}$.
\end{proof}

To compare flag and face counts, we now describe how to obtain many distinct faces from a single flag.
To construct a face of rank $s$, we move up one rank at each of $s$ marked steps.

\begin{definition}[Marking a flag]
Given $C$ and $M\subseteq\{1,\ldots,r\}$, start at $X_0=\varnothing$.
If $i\notin M$, put $X_i=X_{i-1}$.
If $i\in M$, choose a cover $X_i$ of $X_{i-1}$ with $X_i\subseteq C_i$ and $X_i\not\subseteq C_{i-1}$.
Let $n(C,M)$ count the possible outputs $X_r$ and put $n(M)=\gm{n(C,M)}_C$.
\end{definition}

A move always exists since the covers of $X_{i-1}$ in $C_i$ span $C_i$.
At a marked step $X_i\cap C_{i-1}$ contains $X_{i-1}$ and is strictly smaller than its cover $X_i$.
Hence at every step $X_{i-1}=X_i\cap C_{i-1}$.
Given $C$ and $X_r$ we recover all choices backwards, and the marks are precisely the steps where $X_i\ne X_{i-1}$.
Thus different markings give disjoint sets of outputs.
Taking one output for each nonempty marking already gives $N(P)\ge 2^r-1$.

We use the marks after the first cut to bound the flag counts in the first two quarters.

\begin{proposition}[Branching]\label{prop:branch}
If $r=4k$ and $M$ consists of any $2k$ of the last $3k$ steps, then $n(M)\ge F_{0,k}F_{k,2k}$.
\end{proposition}

We prove this in Section~\ref{sec:technicalities}.
Writing $\av_C$ for the arithmetic mean over complete flags of $P$ and summing over these markings gives
\[
 N(P)\ge\sum_M \av_C n(C,M)\ge\sum_M n(M)
 \ge \binom{3k}{2k}F_{0,k}F_{k,2k}.
\]
Duality gives the same bound for $F_{2k,3k}F_{3k,4k}$, since it preserves $N(P)$. By Proposition~\ref{prop:cut},
\begin{equation}\label{eq:quarters}
 \frac{\F(P)}{(4k)!}\le\frac{N(P)^4}{D_{4k}},\qquad
 D_{4k}=\binom{4k}{k,k,k,k}\binom{3k}{2k}^{\!2}.
\end{equation}

\newpage
\section{Technicalities}\label{sec:technicalities}

In this section we prove Proposition~\ref{prop:branch} and then deduce Theorem~\ref{thm:flags} from \eqref{eq:quarters}.
We begin by weighting each possible move by the number of ways to complete the construction.

\begin{definition}[Weights]
Let $[A,Y]$ have rank $m=\rk Y-\rk A\ge 2$.
Give its vertices $v$ weights $w_v>0$ and put $Z_J=\sum_{v\not\subseteq J}w_v$ for each facet $J$.
Choose a complete flag $A=D_0\subsetneq\cdots\subsetneq D_m=Y$ uniformly at random and write $V=D_1$ and $B=D_{m-1}$.
Let $\gm{\cdot}$ denote the geometric mean over these flags.
\end{definition}

We compare the weight outside the last facet with the weight of the first vertex.
The following proposition and its proof are motivated by a lemma of Alon et al.~\cite[Lemma~10]{alon}.

\begin{proposition}[Weighted step]\label{prop:weighted}
Fix $s\in\{1,\ldots,m\}$ and let $H=D_s$ be the face of the chosen flag at rank $s$ in $[A,Y]$, so that $s=\rk H-\rk A$. Then
\begin{equation}\label{eq:weighted}
  \gm{Z_B}\ge\gm{w_V\frac{u(A,H)}{u(V,H)}}.
\end{equation}
\end{proposition}
\begin{proof}
From facet down to vertex, replace each internal face by the other face between its current neighbours.
Each swap permutes the flags (cf.~\cite{ref6}), so the new vertex $V'$ has the same distribution as $V$.
The new facet is not contained in $B$.
The same holds at every later swap, since the join of the old face in $B$ and its replacement is the new face above.
Thus $V'\not\subseteq B$.

Put $c_v=\min_{J:\,v\not\subseteq J}Z_J$.
Thus $\gm{Z_B}\ge\gm{c_{V'}}=\gm{c_V}$.
We claim that
\[
  \sum_{v\subseteq H}\frac{w_v}{c_v}\le s.
\]
Start with $G=H$. Choose a facet $J$ of least $Z_J$ among those not containing $G$.
For each vertex $v$ of $G$ outside $J$ we have $c_v=Z_J$, since every facet missing $v$ fails to contain $G$.
These vertices have total weight at most $Z_J$, so they contribute at most $1$ to the sum.
Replace $G$ by $G\cap J$ and repeat until we reach $A$. There are at most $s$ steps, since each lowers the rank.

For fixed $H$, write $\av(\,\cdot\mid H)$ for the arithmetic mean over all complete flags of $[A,Y]$ passing through $H$.
Among these flags the proportion with $V=v$ is
$\F(v,H)/\F(A,H)=u(v,H)/(s\,u(A,H))$, since the part above $H$ can be chosen independently.
Hence
\[
 \av\left(\frac{w_V\,u(A,H)}{c_V\,u(V,H)}\,\middle|\, H\right)
 =\frac{1}{s}\sum_{v\subseteq H}\frac{w_v}{c_v}\le 1.
\]
Averaging over $H$ with weights proportional to the number of flags through $H$ gives the same bound for the arithmetic mean over all flags.
By AM--GM the geometric mean of the ratio is also at most $1$.
Multiplying by $\gm{c_V}$ gives
\[
 \gm{w_V\frac{u(A,H)}{u(V,H)}}\le\gm{c_V}\le\gm{Z_B},
\]
which is \eqref{eq:weighted}.
\end{proof}

\enlargethispage{26pt}
\begin{proof}[Proof of Proposition~\ref{prop:branch}]
Suppose the first $t-1$ steps are marked and the next mark is at $i>t$.
Move this mark to $t$ to obtain $M'$.

Both markings force $X_{t-1}=C_{t-1}$. Fix $A=C_{t-1}$ and the flag from $Y=C_i$ upwards.
For each vertex $v$ of $[A,Y]$, let $w_v$ count the completions from $X_i=v$.
These weights depend only on the fixed data.

For $M$ we may choose any vertex outside $B=C_{i-1}$ at step $i$, so $n(C,M)=Z_B$.
For $M'$ we must choose $V=C_t$ and stay there through step $i$, so $n(C,M')=w_V$.
All flags in $[A,Y]$ have equally many extensions.
Apply \eqref{eq:weighted} with $H=C_q$ and $s=q-t+1$, where $t\le q<i$, then take geometric means over all flags to get
\[
  \frac{n(M)}{n(M')}\ge
  \gm{\frac{u(C_{t-1},C_q)}{u(C_t,C_q)}}_C
  =\frac{F_{t-1,q}}{F_{t,q}}.
\]
Now move $i_1<\cdots<i_{2k}$ to $1,\ldots,2k$ in order.
Since $i_t\ge k+t$, we can take $q=k$ for the first $k$ marks and $q=2k$ for the rest.
When the marks are at $1,\ldots,2k$, we have $X_r=X_{2k}=C_{2k}$, since $X_{2k}\subseteq C_{2k}$ and both faces have rank $2k$.
Thus $n(\{1,\ldots,2k\})=1$, and multiplying the $2k$ inequalities gives
\[
  n(M)\ge
  \prod_{t=1}^{k}\frac{F_{t-1,k}}{F_{t,k}}\,
  \prod_{t=k+1}^{2k}\frac{F_{t-1,2k}}{F_{t,2k}}
  =F_{0,k}F_{k,2k}. \qedhere
\]
\end{proof}

\newpage
\begin{proof}[Proof of Theorem~\ref{thm:flags}]
By Stirling's formula, $D_{4k}^{1/(4k)}\to 4\cdot 3\sqrt{3}/2=6\sqrt{3}$.
Both $N(P)$ and $\F(P)/d!$ multiply under Cartesian products, since nonempty faces are pairs and flag steps interleave after the initial vertex.

Apply \eqref{eq:quarters} to $P^{\times n}\times\Delta_3$ with $4\mid n$.
Its rank is $r=nd+4$. Since the tetrahedron has $15$ nonempty faces and $24$ flags, we get
\[
  4\left(\frac{\F(P)}{d!}\right)^n\le\frac{r\,15^4\,N(P)^{4n}}{D_r}.
\]
Take $n$th roots and let $n\to\infty$, noting that $r/n\to d$.
\end{proof}

\begin{remark}
The exponent $4$ in our partial answer to B\'ar\'any's question comes from making $3$ cuts and then applying Proposition~\ref{prop:branch} to $P$ and its dual.
A single cut would give exponent $3$ at the expense of a worse leading coefficient.
A modification of our argument gives exponent $2$.
We do not know how to reach exponent $1$ by these methods.
\end{remark}

\end{document}